\documentclass{article}
\usepackage{graphicx} 
\usepackage[margin=1in]{geometry}
\usepackage{amsmath,amssymb,amscd,amsthm}
\usepackage{mathrsfs}
\usepackage{hyperref}
\hypersetup{colorlinks=true,linkcolor=blue,citecolor=red}
\usepackage{indentfirst}
\title{McDuff property and tensor product of type $\II$ factors}
\author{Yuanshun Wang}
\date{}

\theoremstyle{plain}
\newtheorem{theorem}{Theorem}[section]

\newtheorem{lemma}{Lemma}[section]

\theoremstyle{definition}
\newtheorem{definition}{Definition}[section]
\newtheorem{remark}{Remark}[section]

\newcommand{\N}{\mathbb{N}}

\newcommand{\ot}{\overline{\otimes}}
\newcommand{\om}{\omega}
\newcommand{\II}{\mathrm{II}_1}

\begin{document}
\maketitle
\begin{abstract}
In this paper, we prove the following results. Let $M$ and $N$ be separable type $\II$ factors. If $M\ot N$ is a McDuff factor, then either $M$ or $N$ is a McDuff factor. Let $M$ and $N$ be super McDuff factors, then $M\ot N$ is also a super McDuff factor. These results answer two open problems. No AI was used in the research for this paper or the preparation of it.

\end{abstract}

\section{Introduction}
The classification of von Neumann factors stands as one of the most fundamental and long-standing problems in operator algebra theory, with deep connections to quantum field theory, group representation theory, and ergodic theory. Since the pioneering work of Murray and von Neumann \cite{MvN43}, central sequences have played a decisive role in distinguishing type $\II$ factors. Murray and von Neumann introduced property $\Gamma$-equivalent to the existence of nontrivial central sequences-and showed that the hyperfinite $\II$ factor $R$ enjoys property $\Gamma$ while the free group factor $L(\mathbb F_2)$ does not, thereby producing the first example of two non-isomorphnic separable $\II$ factors.

In her landmark work \cite{McD70a}, Dusa McDuff discovered a strictly stronger phenomenon: a $\II$ factor $M$ may admit two non-commuting central sequences. She proved that this condition is equivalent to the tensor absorption $M\cong M \ot R$, where $R$ denotes the unique injective (hyperfinite) $\II$ factor. Factors satisfying these equivalent conditions are now called "McDuff factors". In the language of ultraproducts, McDuff's theorem asserts that $M$ is McDuff if and only if its central sequence algebra $M\cap M^\omega$ is non-abelian, hence a type $\II$ von Neumann algebra \cite{McD70a, Dix69}. McDuff further constructed uncountably many pairwise non-isomorphic separable McDuff $\II$ factors, revealing that the classification problem remains extraordinarily rich even within this class. Subsequent work of Boutonnet, Chifan, and Ioana \cite{BCI17} showed that McDuff's examples are in fact pairwise non-elementarily equivalent, establishing the central sequence algebra as a powerful invariant not only for isomorphism but also for first-order theory.

Problem A (Primality of the McDuff property under tensor products).

If $M\ot N$ is a McDuff $\II$ factor, must at least one of $M$ or $N$ be McDuff?\\

This question was explicitly raised as Problem 22 in the recent survey of fifty open problems on ultraproduct $\II$ factors \cite{Ela26}. The difficulty lies in the possibility that $M\ot N$ could acquire non-commuting central sequences through a "mixed" mechanism even when both $M'\cap M^\omega$ and $N'\cap N^\omega$ are abelian. Hashiba's commutation theorem \cite{Has20} gives partial information, but the general implication has remained open. We resolve this question in the affirmative, proving that the McDuff property is prime with respect to tensor products: if $M\ot N$ is McDuff, then either $M$ or $N$ (or both) is McDuff. The proof combines a refined analysis of mixed central sequences inspired by the work of Marrakchi \cite{Mar17}.

\begin{theorem}
Let $M$, $N$ are be seperable $\II$ factors. If $M\ot N$ is a McDuff factor, then either $M$ or $N$ is a McDuff factor.
\end{theorem}

\rule{2cm}{0.5pt}\\

School of Mathematical Sciences, Hebei Normal University\\

\thanks{Email address: wangys.love@163.com (Y. Wang)}

\newpage

The fine structure of the central sequence algebra $M'\cap M^\omega$ has since become a major object of study. While McDuffness only requires $M'\cap M^\omega$ to be non-abelian, recent investigations have focused on progressively stronger conditions on this algebra. Goldbring and Hart \cite{GH17} introduced the class of "super McDuff" factors, defined by the requirement that $M'\cap M^\omega$ is itself a $\II$ factor-that is, its center is trivial.\\ 

Problem B (Closure of super McDuffness under tensor producs).

If $M$ and $N$ are super McDuff $\II$ factors, is $M\ot N$ also super McDuff?

The class of McDuff factors is trivially closed under tensor products: if $M\cong M\ot R$ and $N\cong N\ot R$, then $M\ot N\cong (M\ot N)\ot R$. The corresponding question for super McDuffness is far more delicate, because the central sequence algebra of a tensor product can strictly exceed the tensor product of the central sequence algebras, and the factoriality of $M'\cap M^\omega$ and $N'\cap N^\omega$ does not immediately imply factoriality of their "mixed" enlargement. We establish that the super McDuff property is indeed stable under tensor products. More precisely, we show that
$$(M\ot N)'\cap (M\ot N)^\omega$$
is a $\II$ factor whenever both $M'\cap M^\omega$ and $N'\cap N^\omega$ are $\II$ factors, and we identify the precise subalgebra generated by the "pure" and "mixed" central sequences. This result also implies that the uniformly super McDuff property \cite{GJEP23}-equivalent to the Brown property-is preserved under tensor products.

\begin{theorem}
Let $M,N$ be super McDuff $\II$ factors. Then $M\ot N$ is also super McDuff.
\end{theorem}

The proofs of these results draw on a synthesis of techniques from central sequence algebra computations \cite{Mar17}. Along the way, we establish several structural results on central sequence algebras of tensor porducts that are of independent interest, including a complete description of the center of $(M\ot N)'\cap (M\ot N)^\omega$ in terms of the centers of $M'\cap M^\omega$ and $N'\cap N^\omega$.

The paper is organized as follows. In Section 2, we recall preliminaries on tracial ultraproducts, central sequence algebras, and the definitions of McDuff and super McDuff, along with the key equivalent charaterizations used throughout. Section 3 is devoted to Prolem A: we prove the primality of the McDuff property under tensor products. Section 4 treats Problem B, establishing closure of super McDuffness under tensor products and describing the structure of the resulting central sequence algebra.

Let $(M, \tau)$ be a tracial von Neumann algebra with a fixed normal faithful trace $\tau$. We call that $M$ is seperable if $M_*$ is seperable, or equivalently, the GNS construction $L^2(M,\tau)$ of $M$ with respect to $\tau$ is a seperable Hilbert space.\\

Acknowledgements: The author thank his advisor professor Junsheng Fang for many valuable discussions on the paper. This version is a preliminary version, and a new version of this paper will be posted in the near future. 

\section{Preliminaries}
Let $\omega$ is a free ultrafilter on $\mathbb{N}$, and $M$ be a seperable $\II$ factor, acting on Hilbert space $H$.
\begin{definition}(Von Neumann algebras and $\II$ factors)\\
1. Von Neumann algebras: if $A$ is a strongly closed $*$-subalgebra of $B(H)$, containing the identity operator, we call $A$ a \emph{von Neumann algebra} on $H$.\\
2. Tracial von Neumann algebras: a \emph{tracial von Neumann algebra} $(M,\tau)$ is a von Neumann algebra $(M,H)$ equipped with a faithful tracial state $\tau$ whose restriction to the unit ball is continuous with respect to the weak-operator topology.\\
3. $\II$ factors: a $\II$ \emph{factor} is an infinite dimensional tracial von Neumann algebra $M$ whose center is reduced to the scalar operators.
\end{definition}

\begin{lemma}(Double commutant theorem)\cite{KR97a,Mur90}
If $A$ is a self-adjoint algebra of operators containing the identity operator and acting on the Hilbert space $H$, then the weak- and strong-operator closures of $A$ coincide with $(A')'$.
\end{lemma}

\begin{lemma}(Kaplansky density theorem)\cite{KR97a,Mur90}
If M is a self-adjoint algebra of operators, then each A in $(\overline{M^{SOT}})_1$, the unit ball of $\overline{M^{SOT}}$, lies in $\overline{(M)_1^{SOT}}$, the strong-operator closure of the unit ball $(M)_1$ of $M$. If $H$ is a self-adjoint operator in $(\overline{M^{SOT}})_1$, then $H$ is in the strong-operator closure of the set of self-adjoint operators in $(M)_1$.
\end{lemma}

\begin{definition}(Ultrapower of a tracial von Neumann algebra)\\
Let $M$ is a tracial von Neumann algebra with a faithful normal trace $\tau_M$:\\
1.Bounded sequence algebras: $l^\infty(M)=\{(x_n)_{n\in N}\subseteq M|\sup_{n\in N}||x_n||<\infty\}$.\\
2.Trace zero ideal: $\tau_\omega=\{(x_n)\in l^\infty(M)|\lim_{n\to\omega}\tau_M(x_n^*x_n)=0\}$.\\
3.Ultrapower: $M^\omega=l^\infty(M)/I_\omega, \tau_{M^\omega}=\lim_{n\to \omega}\tau_M(x_n)$.\\
4.Diagonal embedding: $M$ is naturally embedding to $M^\omega$ by constant sequence:
$a\to (a,a,a,...)$, we equal $M$ to the image of $M^\omega$.\\

\end{definition}

\begin{definition}(Central sequence algebras)
Let $M$ be a tracial von Neumann algebra with a normalized trace $\tau_M$. Let $\omega$ be a free ultrafilter on $\N$. The \emph{ultrapower} of $M$ is denoted by $M^\om$, and the \emph{central sequence algebra} of $M$ is defined as
$$M_\omega=M'\cap M^\om :=\big\{x\in M^\omega: [x,a]=0, \forall a\in M\big\}.$$
It is a subalgebra of $M^\omega$.
\end{definition}

\begin{definition}(McDuff factors)
A $\II$ factor $M$ is called \emph{McDuff} if $M'\cap M^\om$ is non-abelian, and equvalently $M\cong M\ot R$, where $R$ is a hyperfinite $\II$ factor. A $\II$ factor $M$ is called \emph{super McDuff} if $M'\cap M^\om$ is itself a $\II$ factor, that is, its center is trival: $Z(M'\cap M^\omega)=C$.
\end{definition}

\begin{definition}(Full factor)\\
1.Full factor: if $M_\omega=C$, we call $M$ is a full (complete) $\II$ factor, and equivalently, $M$ is non-$\Gamma$.\\
2.Formule of tensor product of central sequence algebras: if $N$ is a full seperable factor, then for any $\II$ factor $P$, there exists isomorphism
$$(N\ot P)_\omega\cong P_\omega.$$
In particular, let $P=R$, we have $(N\ot R)\cong R_\omega$. This conclusion was proposed firstly by Connes, and Fang-Ge-Li gave the complete proof \cite{FGL06}.

\end{definition}

All tensor products in this article are \emph{von Neumann algebraic tensor products} $\ot$.

\section{McDuff factors}
\begin{lemma}
For $\forall n$ and $\eta>0$, there exists an integer $k=k(n,\eta)$, such that for any $\II$ factor $(N,\tau)$ and any commutative self-adjoint contraction elements $x_1,...,x_n\in N$, there exists a type-I$_{k_n}$ subfactor $F\subseteq N$, such that its diagonal masa $D\subseteq F$, and self-adjoint contractions $y_1,...,y_n\in D$, satisfying $||x_i-y_i||_{2,\tau}<\eta (1\leq i\leq n)$.
\end{lemma}
\begin{proof}
Since $x_1,...,x_n$ are abelian contractions, $W^*(x_1,...,x_n)$ is a separable abelian von Neumann algebra, and $W^*(x_1,...,x_n)\subseteq A\subseteq N$, such that $A\cong L^\infty[0,1]$. Choose a sequence of projections $\{e_{i,j}:1\leq i<+\infty,1\leq j\leq 2^i\}$ such that\\
1.$e_{11}+e_{12}=1$;\\
2.$e_{i,j}=e_{i+1,2j-1}+e_{i+1,2j}$;\\
3.$\tau(e_{i,j})=\frac{1}{2^j}$.\\
Let $B$ be the linear space generated by $e_{i,j}$. Then $B$ is a strongly dense $*$-subalgebra of $A$. By the Kaplansky density theorem (Lemma 2.2), there exists self-adjoint elements $y_1,...,y_n\in B$, $||y_i||\leq 1, ||x_i-y_i||_{2,\tau}<\eta, 1\leq i\leq n$. Clearly, $W^*(y_1,...,y_n)$ is contained in a diagonal masa $D$ of a type I$_{k_n}$ subfactor of $N$.
\end{proof}

\begin{lemma}
For every $n\in \mathbb{N}$ and each $\epsilon>0$, there is a $\delta(\epsilon)>0$ such that for any finite factor von Neumann algebra $M$ with tracial state $\tau$, if $A_1,..., A_n\in M$ are self-adjoint contractions in $M$ such that $||[A_i, A_j]||_{2,\tau}<\delta(\epsilon)$ for $1\leq i,j\leq n$, then there are self-adjoint commuting contractions $\{B_1,...,B_n\}$ in $M$ satisfying $||A_i-B_i||_{2,\tau}<\epsilon$ for $1\leq i\leq n$ and $W^*(B_1,B_2,...,B_n)$ is contained in a diagonal masa of type I$_{k_n}$ subfactor of $M$.
 
\end{lemma}

\begin{proof}
Step 1: we use proofs by contradiction and ultraproduct reductions.\\
We assume the theorem does not hold, then there exist $n$ and $\epsilon_0$, such that for every $m$, we can find a finite factor $(M_m, \tau_m)$ and self-adjoint contraction elements $A_{1,m},...,A_{n,m}\in M_m$, satisfying $||[A_{i,m}, A_{j,m}]||_{2,\tau_m}<\frac{1}{m}$, but there does not exist self-adjoint abelian contraction elements $B_{1,m},...,B_{n,m}$, satisfying $||A_{i,m}-B_{i,m}||_{2,\tau_m}<\epsilon_0$ and $B_{1,m},...,B_{n,m}$ are located in the diagonal masa of some type-I$_{k_n}$ subfactor of $M_m$. Take a free ultrafilter $\omega$, and we construct an ultraproduct
$$\pi_{m=1}^\omega M_m=l^\infty(\mathbb{N},M_m)/I_\omega, \tau_\omega([x_m])=\lim_\omega\tau_m(x_m).$$
Let $a_i=[(A_{i,m})_{m\geq 1}]\in M^\omega$, then every $a_i$ is a self-adjoint element, and 
$$||[a_i,a_j]||_{2,\tau_\omega}=\lim_\omega||[A_{i,m},A_{j,m}]||_{2,\tau_m}=0.$$
Therefore, $[a_i,a_j]=0$, that is, $a_1,...,a_n$ is a set of mutually commutative self-adjoint contraction elements.\\
Step 2: we apply Lemma 3.1 in the ultraproducts.\\
For the commutant elements $a_1,...,a_n\in \pi_{m=1}^\omega M_m$, we take $\eta=\epsilon_0$ and apply Lemma 3.1. Then there exists the integer $k=k(n,\epsilon_0)$, and a type-I$_{k_n}$ subfactor $F\subseteq M^\omega$ such that its diagonal masa $D\subseteq F$, and self-adjoint contractions $b_1,...,b_n\in D$, satisfy $||a_i-b_i||_{2,\tau_\omega}<\epsilon_0$. Since $D$ is the masa of a type-I$_{k_n}$ factor, there exist mutual orthogonal equivalent projections $p_1,...,p_k, \sum_j p_j=1$, and $\lambda_{i,j}\in [-1,1]$, such that $b_i=\sum_{j=1}^k \lambda_{i,j}p_j$.\\
Step 3: the finite dimensional subfactors can be promoted to the original ones.\\
For $\omega$-almost all $m$, let $p_j=(p_{j,m})$, where $\{p_{j,m}\}$ is mutually orthogonal, $\sum_{j=1}^k p_{j,m}=1$, and $\tau(p_{j,m})=\frac{1}{k}$. Let $D_m$ is a abelian algebra generated by $p_{1,m},...,p_{k,m}$. There exists a type-I$_k$ subfactor $F_m\subseteq M_m$, such that $D_m$ is the diagnal masa of $F_m$. Define $B_{i,m}=\sum_{j=1}^k\lambda_{i,j}p_{j,m}$, then $b_i=(B_{i,m})$. Since $||a_i-b_i||_{2,\tau_\omega}<\epsilon_0$, $\exists N, m>N$,
$$||A_{i,m}-B_{i,m}||_{2,\tau_m}<\epsilon_0.$$
Meantime, $B_{1,m},...,B_{n,m}$ are located in the diagonal masa $D_m$ of $F_m$, which contradicts to the choice of $M_m,A_{1,m},...,A_{n,m}$.

\end{proof}

\begin{lemma}
If $M$ is a type $\II$ factor and $A\cong L^\infty[0,1]$, then $L^2((M\ot A)^\omega)\subseteq L^2(M)^\omega\ot L^2(A)$.
\end{lemma}

\begin{proof}
Step 1: the isomorphism transformation of the target space.\\
From the isomorphism of Hilbert tensor product and vector value $L^2$ space, we have
$$L^2(M)^\omega\ot L^2(A)\cong L^2([0,1], L^2(M)^\omega),$$
The right side is the square integral function space of taking value $L^2(M)^\omega$, in which the inner product is 
$$<\xi,\eta>=\int_{[0,1]}<\xi(t),\eta(t)>_{L^2(M)^\omega}d\mu(t),$$
where $\mu$ is the Lebesgue measure on $[0,1]$. We only need to construct the isometric imbedding 
$$L^2((M\ot A)^\omega)\to L^2([0,1], L^2(M)^\omega).$$
Step 2: we construct the imbedding map.\\
For any element $(x_n)\in(M\ot A)^\omega$(that is $x_n\in l^\infty(M\ot A)$), we define the function
$$\xi:[0,1]\to L^2(M)^\omega, \xi(t)=(x_n(t)),$$
that is, for any $t\in [0,1]$, mapping the sequence $\{x_n(t)\}$ in $M$ to the ultraproduct equivalence of the sequence in $L^2(M)^\omega$.\\
Step 3: we verify that the map $\xi$ is well defined.\\
We need to verify: if $(x_n)\in I_\omega(M\ot A)$(that is $\lim_{n\to\omega}||x_n||_2=0$), then $\xi(t)=0$ holds for almost all $t\in [0,1]$. From the integral representation of 2-norm:
$$||x_n||_2^2=\int_X||x_n(t)||_2^2d\mu(t)\to 0(n\to\omega).$$
Since $||x_n(t)||_2^2\geq 0$, by Fatou lemma:
$$\int_{[0,1]}\lim_{n\to\omega}||x_n(t)||_2^2d\mu(t)\leq\lim_{n\to\omega}\int_{[0,1]}||x_n(t)||_2^2d\mu(t)=0.$$
Therefore, $\lim_{n\to\omega}||x_n(t)||_2^2=0$ holds for almost all $t$, that is, $(x_n(t))=0$ is hold almost everywhere in $L^2(M)^\omega$, so $\xi=0$. This indicates that the map $(x_n)\to\xi$ is independent to the choice of the representative element, and is well defined.\\
Step 4: the proof of the isometric property.\\
For $\forall(x_n)\in L^2((M\ot A)^\omega)$, we calculate the norm of both sides:\\
the square of the left norm:
$$||(x_n)||_2^2=\lim_{n\to\omega}||x_n||_2^2=\lim_{n\to\omega}\int_{[0,1]}||x_n(t)||_2^2d\mu(t),$$
the square of the right norm:
$$||\xi||_{L^2([0,1],L^2(M)^\omega)}^2=\int_{[0,1]}||\xi(t)||_{L^2(M)^\omega}^2d\mu(t)=\int_{[0,1]}\lim_{n\to\omega}||x_n(t)||_2^2d\mu(t).$$
Since $x_n\in l^\infty(M\ot A)$, we denote $c=\sup_n||x_n||<\infty$, then for all $n$ and almost all $t$, we have
$$||x_n(t)||_2\leq||x_n(t)||_M\leq||x_n||\leq c,$$
that is the sequence $\{x_n(t)\}$ is uniformly bounded, and the dominating function is the constant $c^2$.\\
By the Lebesgue dominating convergence theorem, integrals and limits can be interchanged:
$$\int_{[0,1]}\lim_{n\to\omega}||x_n(t)||_2^2d\mu(t)=\lim_{n\to\omega}\int_{[0,1]}||x_n(t)||_2^2d\mu(t).$$
So the norm of both sides are equal:
$$||\xi||_{L^2([0,1],L^2(M)^\omega)}=||[(x_n)]||_{L^2((M\ot A)^\omega)}.$$
The isometric map is injective, so we get the isometric imbedding of  $L^2((M\ot A)^\omega)$ to $L^2(M)^\omega\ot L^2(A)$, that is, the inclusion holds.

\end{proof}

\begin{lemma}\cite{Mar17}
Let $M$ and $N$ be finite von Neumann algebras. Fix a tracial state $\tau$ on $M$ and pick an orhtonormal basis $(e_n)_{n\in N}$ of $(M,\tau)$. Let $A=L^\infty(T^N)=L^\infty(T)^{\ot N}$ and for each $n\in N$, let $u_n\in U(A)$ be the canonical generator of the nth copy of $L^\infty(T)$. Let $V:L^2(M)\to L^2(A)$ be the unique (non-surjective) isometry which sends $e_n$ to $u_n$ for every $n\in N$.\\
Then the naturally defined ultraproduct isometry
$$(V\otimes 1)^\omega: L^2(M\ot N)^\omega\to L^2(A\ot N)^\omega$$
sends $L^2((M\ot N)^\omega)$ into $L^2((A\ot N)^\omega)$.

\end{lemma}

\begin{lemma}
If $(x_n)\in (M\ot N)^\omega$ and $\forall\sigma\in N_*$, $(\Phi_\sigma(x_n))=0$ in $M^\omega$, then $(x_n)=0$ holds in $(M\ot N)^\omega$. 
\end{lemma}
\begin{proof}
The condition is that for $\forall\sigma\in N_*=L^1(N,\tau)\supseteq L^2(N,\tau)$, $(\Phi_\sigma(x_n))=0$ in $M_\omega$, that is, $||\Phi_\sigma(x_n)||_2\to 0$.\\
Let $v:L^2(N,\tau)\to L^2(A,\tau)$ be a isometry as in Lemma 3.4, $\forall\sigma(t)\in(L^2(A,\tau))^*$,
\begin{align*}
<(1\otimes v)(x_n), 1\otimes \sigma(t)>&=<x_n, 1\otimes v^*(1\otimes\sigma(t))>\\
&=<x_n, 1\otimes v^*\sigma(t)>=\Phi_{v^*\sigma(t)}(x_n).
\end{align*}
Then $(\Phi_{v^*\sigma(t)}(x_n))=0$ in $M^\omega\subseteq L^2(M)^\omega$.\\
Let $x=(x_n)\in L^2(M\ot N)^\omega$, by Lemma 3.3 and Lemma 3.4, we have
$$(1\otimes v)^\omega(x)=(1\otimes v(x_n))\in L^2((M\ot A)^\omega)\subseteq L^2(M)^\omega\ot L^2(A).$$
For $\forall\rho\in (L^2(M)^\omega)^*$, $\sigma(t)\in (L^2(A))^*$, we have
$$\rho\otimes\sigma((1\otimes v)^\omega(x))=\rho(\Phi_{v^*\sigma(t)}(x))=0$$
since $(1\otimes v)^\omega$ is on isometry, which implies $(1\otimes v)^\omega(x)=0\Rightarrow x=(x_n)=0$.

\end{proof}

\begin{lemma}\cite{KR97b}
If $M_1,...,M_n$ are von Neumann algebras and $M=M_1\ot...\ot M_n$, then the predual $M_*$ is the norm-closed subspace of the dual space $M^*$ generated by the set of all normal product states of $M$.

\end{lemma}

\begin{lemma}
If $M, N$ are tracial von Neumann algebras, $x=(x_n)\in (M\ot N)^\omega$, slice mapping $\Phi_\sigma: M\ot N\to M$, $\Phi_\sigma(a\otimes b)=\sigma(b)a$. If $\exists A\subseteq M$, such that $(\Phi_\sigma(x_n))\in A^\omega, \forall \sigma\in(N_*)$, then $x\in (A\ot N)^\omega$.

\end{lemma}

\begin{proof}
Fact 1 (A trace preserving conditional expectation): there exists a unique trace preservating normal conditional expectation: $E_A:M\to A$, satisfying $\tau_M\circ E_A=\tau_M$. It can be extended to
$$E_A\otimes id_N: M\ot N\to A\ot N.$$
Fact 2 (A slice mapping can commute with the conditional expectation): for any normal state $\sigma\in (N_*)_+$,
$$\Phi_\sigma\circ (E_A\otimes id_N)=E_A\circ \Phi_\sigma.$$
Verification: for $a\otimes b\in M\odot N$,
\begin{align*}
\Phi_\sigma((E_A\otimes id_N)(a\otimes b))&=\Phi_\sigma(E_A(a)\otimes b)=\sigma(b)E_A(a)\\
&=E_A(\sigma(b)a)=E_A(\Phi_\sigma(a\otimes b)).
\end{align*}
From the linearity and normality, by Lemma 3.6, the equality can be extended to the whole $M\ot N$.\\
Fact 3 (We prove $x\in (A\ot N)^\omega$): By Fact 2, we get
$$\Phi_\sigma^\omega(E_A\otimes id_N)^\omega=(E_A)^\omega\circ\Phi_\sigma^\omega.$$
Since $\Phi_\sigma^\omega(x)\in A^\omega$, and $E_{A^\omega}=(E_A)^\omega$,
\begin{align*}
0&=E_{A^\omega}\circ\Phi_\sigma^\omega(x)-\Phi_\sigma^\omega(x)\\
 &=\Phi_\sigma^\omega((E_A\otimes id_N)^\omega(x)-x),
\end{align*}
for $\sigma\in N_*$.
By Lemma 3.5, $x=(E_A\otimes id_N)^\omega(x)\in (A\ot N)^\omega$.

\end{proof}

\begin{theorem}
Let $M$, $N$ are be seperable $\II$ factors. If $M\ot N$ is a McDuff factor, then either $M$ or $N$ is a McDuff factor.
\end{theorem}
\begin{proof}
Assume $M\ot N$ is McDuff, that is, $(M\ot N)_\omega$ is non-abelian. Assume $M_\omega$ is abelian, we need to prove that $N_\omega$ is non-abelian.\\
We can find $x=(x_n), y=(y_n)\in (M\ot N)_\omega$ with $||x_n||_\infty,||y_n||_\infty\leq 1$ $x_n=x_n^*,y_n=y_n^*$, and $\exists \delta>0$, such that $||[x_n,y_n]||_2\geq\delta$ for all $n$. Since $N$ is seperable, there exists a dense subsequence $\{\sigma_n\}_{n=1}^\infty$ in the set of normal states set of $N$. Clearly, we may assume $\sigma_n(b)=\tau(bh_n)$, where $h_n\in N$ is a positive element with $\tau(h_n)=1, b\in N$. Consider the slice mapping $\Phi_k:M\ot N\to M$ defined by $\Phi_k(a\otimes b)=\sigma_k(b)a$. In the following, We prove that $(\Phi_k(x_n)),(\Phi_k(y_n))\in M_\omega$, for $\forall k$.\\
Note that
\begin{align*}
||\Phi_k(x_n)a-a\Phi_k(x_n)||&=||\Phi_k(x_n\cdot a\otimes 1)-\Phi_k(a\otimes1\cdot x_n)||_2^2\\
&=||\Phi_k([x_n,a\otimes1])||_2^2=\tau(\Phi_k([x_k,a\otimes1]^*)\Phi_k([x_n,a\otimes1]))\\
&\leq\tau(\Phi_k([x_n,a\otimes1]^*[x_n,a\otimes1]))=(\tau\otimes\sigma_k)([x_n,a\otimes 1]^*[x_n,a\otimes 1])\\
&=\tau\otimes\tau([x_n,a\otimes1]^*[x_n,a\otimes1](1\otimes h_k))\\
&\leq||h_k||\cdot||[x_n,a\otimes1]||_2^2
\end{align*}
Thus $(\Phi_k(x_n))\in M_\omega$ for all $k$. Similarly, $(\Phi_k(y_n))\in M_\omega$ for all $k$.\\
Let $z_1,z_2,...,z_n,...$ be a set $||\cdot||_2$-dense in $(M)_1$.\\
Because $M_\omega$ is abelian, so there exists $n_1$, such that $$||[\Phi_1(x_{n_1}),\Phi_1(y_{n_1})]||_2<\delta(1),$$ 
$$||[\Phi_1(x_{n_1}),z_1]||_2<1, ||[\Phi_1(y_{n_1}),z_1]||_2<1,$$
where $\delta(1)$ is as in Lemma 3.2. By Lemma 3.2, there are self-adjoint contractions $a_1^1,b_1^1$, such that $W^*(a_1^1,b_1^1)$ is contained in diagonal masa $A_1$ of type I$_{k_1}$ subfactor $M_1$ of $M$ and $||\Phi_1(x_{n_1})-a_1^1||_2<1$, $||\Phi_1(y_{n_1})-b_1^1||_2<1$.\\
$\exists\gamma_2>0$. Since $M_\omega$ is abelian, $\exists n_2>n_1$, such that
$$||[\Phi_i(x_{n_2}),\Phi_j(y_{n_2})]||_2<\delta(\frac{1}{2}), 1\leq i,j\leq 2.$$
$$||[\Phi_1(x_{n_2}),\Phi_2(x_{n_2})]||_2<\delta(\frac{1}{2}),||[\Phi_1(y_{n_2}),\Phi_2(y_{n_2})]||_2<\delta(\frac{1}{2}).$$
$$||[\Phi_i(x_{n_2}),z_j]||_2<\frac{1}{2},||[\Phi_i(y_{n_2}),z_j]||_2<\frac{1}{2}, 1\leq i,j\leq 2.$$
$$||[\Phi_i(x_{n_2}),u]||_2<\gamma_2,||[\Phi_i(y_{n_2}),u]||_2\leq\gamma_2,\forall u\in U(M_1).$$
By the averaging technique, $\exists A_2^1,A_2^2,B_2^2,B_2^2\in M_1'\cap M$, such that 
$$||\Phi_i(x_{n_2})-A_2^i||_2<\gamma_2,||\Phi_i(y_{n_2})-B_2^i||_2<\gamma_2, i=1,2.$$
For $\gamma_2$ sufficient small, we would have
$$||[A_2^i,B_2^j]||_2<\delta(\frac{1}{2}),||[A_2^1,A_2^2]||_2<\delta(\frac{1}{2}),||[B_2^1,B_2^2]||_2<\delta(\frac{1}{2}).$$
$$||[A_2^i,z_j]||_2<\frac{1}{2},||[B_2^i,z_j]||_2<\frac{1}{2}.$$
By Lemma 3.2, there exists selfadjoint contractions $a_2^1,a_2^2,b_2^1,b_2^2$, such that $W^*(a_2^1,a_2^2,b_2^1,b_2^2)$ is contained in diagonal masa $A_2$ of type I$_{k_2}$ subfactor $M_2$ of $M'_1\cap M$ and $||A_2^i-a_2^i||_2<\frac{1}{2}, ||B_2^i-b_2^i||_2<\frac{1}{2} (i=1,2)$,
$$\Rightarrow ||\Phi_i(x_{n_2})-a_2^i||_2<||\Phi_i(x_{n_2})-A_2^i||_2+||A_2^i-a_2^i||_2<\frac{1}{2}+\gamma_2.$$
Similarly, $||\Phi_i(y_{n_2})-b_2^i||_2<\frac{1}{2}+\gamma_2$.
\begin{align*}
||[a_2^i,z_j]||_2&=||a_2^iz_j-z_ja_2^i||_2\\
&\leq ||(a_2^i-\Phi_i(x_{n_2}))z_j||_2+||[\Phi_i(x_{n_2}),z_j]||_2+||z_j(a_2^i-\Phi_i(x_{n_2}))||_2\\
&<2(\frac{1}{2}+\gamma_2)+\frac{1}{2}=\frac{3}{2}+2\gamma_2.
\end{align*}
Similarly, $||[b_2^i,z_j]||_2<\frac{3}{2}+2\gamma_2$.
Let $\gamma_3>0$, since $M_\omega$ is abelian, there exists $n_3>n_2$, such that 
$$||[\Phi_i(x_{n_3}),\Phi_j(y_{n_3})]||_2<\delta(\frac{1}{3}), 1\leq i,j\leq 3,$$
and
$$||[\Phi_i(x_{n_3}),\Phi_j(x_{n_3})]||_2<\delta(\frac{1}{3}), ||[\Phi_i(y_{n_3}),\Phi_j(y_{n_3})]||_2<\delta(\frac{1}{3}), 1\leq i\neq j\leq 3.$$
For $z_j\in (M)_1, j=1,2,...$, we have
$$||[\Phi_i(x_{n_3}),z_j]||_2<\frac{1}{3}, ||[\Phi_i(y_{n_3}),z_j]||_2<\frac{1}{3}, 1\leq i,j\leq 3,$$
and for $u\in U(M_1\ot M_2)$, we have
$$||[\Phi_i(x_{n_3}),u]||_2<\gamma_3, ||[\Phi_i(y_{n_3}),u]||_2<\gamma_3.$$
By the averaging technique, $\exists A_3^1,A_3^2,A_3^3,B_3^1,B_3^2,B_3^3\in (M_1\ot M_2)'\cap M$, such that 
$$||\Phi_i(x_{n_3})-A_3^i||_2<\gamma_3, ||\Phi_i(y_{n_3})-B_3^i||_2<\gamma_3, i=1,2,3.$$
By Lemma 3.2, there exist self-adjoint contractions $a_3^1,a_3^2,a_3^3,b_3^1,b_3^2,b_3^3$, such that $W^*(a_3^1,a_3^2,a_3^3,b_3^1,b_3^2,b_3^3)$ is contained in a diagonal masa $A_3$ of type I$_{k_3}$ subfactor $M_3$ of $(M_1\ot M_2)'\cap M$ and $||A_3^i-a_3^i||_2<\frac{1}{3}, ||B_3^i-b_3^i||_2<\frac{1}{3}, i=1,2,3$.
Then we have
$$||\Phi_i(x_{n_3})-a_3^i||_2\leq||\Phi_i(x_{n_3})-A_3^i||_2+||A_3^i-a_3^i||_2<\frac{1}{3}+\gamma_3.$$
Similarly, $||\Phi_i(y_{n_3})-b_3^i||_2<\frac{1}{3}+\gamma_3$. And we have
\begin{align*}
||[a_3^i,z_j]||_2&=||a_3^iz_j-z_ja_3^i||_2\\
&\leq||(a_3^i-\Phi_i(x_{n_3}))z_j||_2+||[\Phi_i(x_{n_3}),z_j]||_2+||z_j(a_3^i-\Phi_i(x_{n_3}))||_2\\
&<2(\frac{1}{3}+\gamma_3)+\frac{1}{3}=1+2\gamma_3.
\end{align*}
Similarly, $||[b_3^i,z_j]||_2<1+2\gamma_3$.
By mathematical induction, let $\gamma_m>0$, there exist $a_m^1,...,a_m^m,b_m^1,...,b_m^m$, such that $W^*(a_m^1,...,a_m^m,b_m^1,...,b_m^m)$ is contained in a diagonal masa $A_m$ of type I$_{k_m}$ subfactor $M_m$ of $(M_1\ot M_2\ot...\ot M_{m-1})'\cap M$, such that 
$$||\Phi_i(x_{n_m})-a_m^i||_2<\frac{1}{m}+\gamma_m, ||\Phi_i(y_{n_m})-b_m^i||_2<\frac{1}{m}+\gamma_m,$$
and
$$||[a_m^i,z_j]||_2<\frac{3}{m}+2\gamma_m, ||[b_m^i,z_j]||_2<\frac{3}{m}+2\gamma_m, i=1,...,m, j=1,2,....$$
Let $B$ be the von Neumann algebra generated by $A_1,A_2,...,A_m,...$, then $B$ is a separable abelian von Neumann subalgebra of $M$. Therefore, there is a separable diffuse abelian von Neumann subalgebra $A$ of $M$ such that $B\subseteq A$. Since $\{\sigma_k\}_{k=1}^\infty$ is dense in the normal states set of $N$, 
$$||\Phi_\sigma(x_{n_m})-\Phi_k(x_{n_m})||_2\leq||\sigma-\sigma_k||\to 0.$$ 
So $(\Phi_\sigma(x_{n_m})),(\Phi_\sigma(y_{n_m}))\in A^\omega$, $\forall \sigma\in N_*$. Let $\tilde{x}=(x_{n_m}),\tilde{y}=(y_{n_m})$ and $\tilde{x},\tilde{y}\in (M\ot N)_\omega$. This implies that $\tilde{x},\tilde{y}\in (A\ot N)_\omega$ by Lemma 3.7 and contradicts to the proof of Theorem E in \cite{Mar17}.

For the sake of completeness, we include the proof of \cite{Mar17}. Since $A$ is abelian, we may assume that $A=L^\infty(T,\mu)$ with $(T,\mu)$ a probability space. Let $\tilde{x}=(\tilde{x}_n),\tilde{y}=(\tilde{y}_n)$, and write $\tilde{x}_n=(t\to \tilde{x}_n(t))\in A\ot N=L^\infty(T,\mu,N)$ with $||\tilde{x}_n(t)||_\infty\leq 1$ for all $n$ and $t$. Similarly, let $\tilde{y}_n=(t\to \tilde{y}_n(t))$. Fix $F\subseteq N$ a finite subset and $\epsilon>0$. Since $\tilde{x},\tilde{y}\in(A\ot N)_\omega$, we know that
$$\lim_{n\to\omega}\mu(\{t\in T|\forall a\in F,||[\tilde{x}_n(t),a]||_2\leq\epsilon\})=1$$
and
$$\lim_{n\to\omega}\mu(\{t\in T|\forall a\in F,||[\tilde{y}_n(t),a]||_2\leq\epsilon\})=1.$$
Moreover, since $||[\tilde{x},\tilde{y}]||_2=\delta>0$, we have
$$\lim_{n\to\omega}\mu(\{t\in t|||[\tilde{x}_n(t),\tilde{y}_n(t)]||_2\geq\frac{\delta}{2}\})>0.$$
Hence, for $n$ large enough, the intersection of these three sets is non-empty, i.e., there exists $t$ such that
$$\forall a\in F,||[\tilde{x}_n(t),a]||_2\leq\epsilon,$$
$$\forall a\in F,||[\tilde{y}_n(t),a]||_2\leq\epsilon,$$
$$||[\tilde{x}_n(t),\tilde{y}_n(t)]||_2\geq\frac{\delta}{2}.$$
Hence, by iterating this procedure, we can extract a sequence $a_k=\tilde{x}_{n_k}(t_k),k\in\mathbb{N}$ and $b_k=\tilde{y}_{n_k}(t_k),k\in\mathbb{N}$ such that $a=(a_k)$ and $b=(b_k)$ are in $N_\omega$ and $||[a,b]||_2\geq\frac{\delta}{2}$. Thus $N_\omega$ is not commutative, i.e., $N$ is McDuff as we wanted.

\end{proof}

\section{Super McDuff factors}
Let $M$ be a von Neumann algebra. We denote by $M_*$ the linear space of all normal (That is, ultraweakly continuous) linear functionals on $M$. Then $M$ is the norm dual of $M_*$. Let $M$ and $N$ be von Neumann algebras. The von Neumann algebraic tensor product. $M \ot N$ of $M$ and $N$ admit certain mappings: slice mappings.\\

\begin{definition}(Slice mapping)
Suppose that $\rho$ and $\sigma$ are normal linear functionals on $M$ and $N$ respectively and $T\in M\ot N$. Then there are bounded linear maps $\Psi_\rho$ and $\Phi_\sigma$ from $M\ot N$ to $N$ and $M$, respectively. Satisfying the following properties:\\
(1) $\Psi_\rho(A\otimes B)=\rho(A)B$, 
$\Phi_\sigma(A\otimes B)=\sigma(B)A$, $\forall A\in M, B\in N$.\\
(2) $\Phi_\sigma((A\otimes I)T(B\otimes I))=A\Phi_\sigma(T)B$, $\forall A,B\in M, T\in M\ot N$.

$\Psi_\rho((I\otimes C)T(I\otimes D))=C\Psi_\rho(T)D$, $\forall C,D\in N, T\in M\ot N$.\\

The mappings $\Psi_\rho$ and $\Phi_\sigma$ are referred to as slice mappings, (of $M\ot N $ onto $M$ and $N$ corresponding to $\rho$ and $\sigma$, respectively). 

\end{definition}

If $\sigma$ is positive, it can be shown $\Phi_\sigma$ is completely positive. The mapping $\sigma\to(\rho\ot \sigma)(T)$ is a bounded linear functional on $N_*$, hence, an element $\Psi_\rho(T)$ in $N$. Symmetrically, we construct an operator $\Phi_\sigma(T)$ in $M$. By Definition 4.1,\\
$$\sigma(\Psi\rho(T))=(\rho\otimes\sigma)(T)=\rho(\Phi_\sigma(T)),\forall T\in M\ot N.$$
This implies that $\Psi_\rho$ and $\Phi_\sigma$ from $M\ot N$ to $N$ and $M$, respectively. ($\eta :M\to N \iff \forall \rho\in N_*, \rho\circ\eta\in M_*$).\\

Let $(M,\tau_M)$ and $(N,\tau_N)$ be two tracial von Neumann algebras. Then the von Neumann algebra tensor product $M\ot N$ is also a tracial von Neumann algebra with a trace $\tau=\tau_M\ot\tau_N$. The following lemma is proposition 1.3.1 of \cite{Con76}.\\

\begin{lemma}
Let ($\xi_n\in l^\infty(H)$), then the following are equivalent:\\
1. uniform integrate conditions: $\forall \epsilon>0, \exists\alpha>0, \lim_{n\to\omega}||e_\alpha(\xi_n)\xi_n||_2<\epsilon$;\\
2. small projections vanish uniformly: $\forall\epsilon>0,\exists\delta>0$, for any projection $p\in M$, if $\tau(p)<\delta$, then $\lim_{n\to\omega}||p\xi_n||_2<\epsilon$.

\end{lemma}

\begin{proof}
1$\Rightarrow$2: Denote $C=\sup_n||\xi_n||_2<\infty$.\\
For any $\epsilon>0$, take $\alpha>0$, such that $\lim_n||e_\alpha(\xi_n)\xi_n||_2<\epsilon/2$, and let $\delta=(\epsilon/(2\alpha))^2$.\\
For any projection $p$ satisfies $\tau(p)<\delta$, we decomposite
$$||p\xi_n||_2\leq||pe_\alpha(\xi_n)\xi_n||_2+||p(1-e_\alpha(\xi_n)\xi_n)||_2.$$
The first item from $||p||\leq 1$, we have $||pe_\alpha(\xi_n)\xi_n||_2\leq ||e_\alpha(\xi_n)\xi_n||_2$;\\
the second item since $(1-e_\alpha(\xi_n))|\xi_n|\leq\alpha 1$,
$$||p(1-e_\alpha(\xi_n))\xi_n||_2^2=\tau(\xi_n^*(1-e_\alpha(\xi_n))p(1-e_\alpha(\xi_n))\xi_n)\leq\alpha^2\tau(p)<\alpha^2\delta=(\epsilon/2)^2.$$
So $||p\xi_n||_2<||e_\alpha(\xi_n)\xi_n||_2+\epsilon/2$, along $\omega$ take limit and we have
$$\lim_{n\to\omega}||p\xi_n||_2<\epsilon/2+\epsilon/2=\epsilon.$$\\
2$\Rightarrow$1: For any $\epsilon>0$, take the corresponding $\delta>0$.\\
By Chebyshev inequality, $\tau(e_\alpha(\xi_n))\leq||\xi_n||_2^2/\alpha^2\leq C^2/\alpha^2$.\\
Take $\alpha>C/\sqrt{\delta}$, then for all $n$, we have $\tau(e_\alpha(\xi_n))<\delta$, from condition 2,
$$\lim_{n\to\omega}||e_\alpha(\xi_n)\xi_n||_2<\epsilon.$$

\end{proof}

\begin{lemma}
Let $(M,\tau)$ be a tracial von Neumann algebra, and $H=L^2(M,\tau)$. Let $_\omega H$ be the set of $\xi=(\xi_n)_{n\in N}\in H_\omega$, which satisfy:
$\epsilon>0,\exists a>0$, such that 
$$\lim_{n\to\omega}||e_\alpha(|\xi_n|)|\xi_n|||_2<\epsilon,$$
where $e_\alpha(|\xi_n|)=\chi_{[\alpha,+\infty)}(|\xi_n|)$. Then $_\omega H$ is a closed subspace of $H_\omega$ and $M^\omega$ acts on $_\omega H$ in a standard way.

\end{lemma}

\begin{lemma}
For any $(x_n)\in l^\infty(M)$, denoted $x=[(x_n)]\in M^\omega$, then
$$||x||=\inf\{\lambda>0|\lim_{n\to\omega}\tau(1_{(\lambda,\infty)}(x_n))=0\},$$
where $1_{(\lambda,\infty)}$ is a characteristic function of $(\lambda,\infty)$.    
\end{lemma}

\begin{proof}
(i) First, we prove 
$$||x||\leq \inf\{\lambda>0|\lim_{n\to\omega}\tau(1_{\lambda,\infty}(x_n)=0\}.$$
Without loss of generality, we set $x_n\geq 0$.
If $\lim_{n\to\omega}\tau(1_{(\lambda,\infty)}(x_n))=0$, let $z_n=x_n1_{[0,\lambda]}(x_n)$, then $||z_n||\leq\lambda$, and
\begin{align*}
||x_n-z_n||_2^2&=\tau(1_{(\lambda,\infty)}(x_n)x_n^2)\\
               &\leq||x_n||^2\tau(1_{(\lambda,\infty)}(x_n))\to 0(n\to\omega),
\end{align*}
so $x=[(z_n)]$, therefore $||x||\leq \lambda$.\\
(ii) If $||x||=r$, we prove that 
$$||x||\geq \inf\{\lambda>0|\lim_{n\to \omega}\tau(1_{(\lambda,\infty)}(x_n))=0\}.$$
otherwise 
$$r<\inf\{\lambda>0|\lim_{n\to \omega}\tau(1_{(\lambda,\infty)}(x_n))=0\}.$$
There exists $x_n\in l^\infty(M)$, $x=(x_n)\in M^\omega$ and $\exists \delta>0$,
$$\lim_{n\to\omega}\tau(1_{(r+\delta,\infty)}(x_n))>0.$$
Let $p=(1_{(r+\delta,\infty)}(x_n))\in M^\omega, p\neq 0$,
$$pxp\leq p||x||p\leq rp,$$
and
$$p_nx_np_n>(r+\delta)p_n,$$
so 
$$pxp=(p_nx_np_n)>(r+\delta)p.$$
It is a contradiction.

\end{proof}

\begin{lemma}
For $\forall x\in M^\omega$, then $\exists z_n\in M$, $||z_n||\leq||x||$, and $x=(z_n)$.
\end{lemma}
\begin{proof}
We denote $r=||x||$, $(x_n)\in l^\infty(M)$, let
$$\sup_n||x_n||=l<\infty.$$
Step 1: The construction of bounded elements.\\
We do polar decomposition for $x_n$, $x_n=u_n|x_n|$, where $u_n\in M$ is a partial isometry. Without loss of generality, we set $x_n\geq 0$.\\
Let $f_r(t)=\min(t,r)$, $t\geq 0$, define
$$z_n=u_nf_r(x_n).$$
By Borel functional calculus, $f_r(x_n)\in M$, so $z_n\in M$.\\
Obviously, $||f_r(x_n)||\leq r$, so
$$||z_n||\leq ||u_n||||f_r||\leq r=||x||.$$
It satisfies the demands of the upper bound of operator norm.\\
Step 2: We verify the difference belongs to the ideal of trace zero.\\
Let $g_r(t)=t-f_r(t)=\max(t-r,0)$, then
$$x_n-z_n=u_ng_r(x_n).$$
Because $u_n^*u_n$ is the support of $x_n$, it commutes with $x_n$, 
$$(x_n-z_n)^*(x_n-z_n)=g_r(x_n)^2.$$
So 
$$||x_n-z_n||_2^2=\tau(g_r(x_n)^2).$$
Step 3: The limit of the remainder term trace is zero.\\
For $\forall \epsilon>0$, 
\begin{align*}
g_r(t)&=(t-r)1_{(r,r+\epsilon]}(t)+(t-r)1_{(r+\epsilon,\infty)}(t)\\
      &<\epsilon 1+l1_{(r+\epsilon,\infty)}(t)\\
      &\leq 2\epsilon^2+2l^21_{(r+\epsilon,\infty)}(t).
\end{align*}
Take traces on both sides,
$$\tau(g_r(x_n)^2)\leq 2\epsilon+2l^2\tau(1_{r+\epsilon,\infty}(x_n)).$$
By Lemma 4.3, $r+\epsilon>r=||x||$, so
$$\lim_{n\to\omega}\tau(1_{(r+\epsilon,\infty)}(x_n))=0,$$
so
$$\limsup_{n\to\omega}\tau(g_r(x_n)^2)\leq 2\epsilon^2.$$
For the arbitrary of $\epsilon$,
$$\lim_{n\to\omega}\tau(g_r(x_n)^2)=0,$$
that is, $(x_n-z_n)\in I_\omega$.\\
In conclusion, $(z_n)=(x_n)=x$, and $||z_n||\leq||x||$ for all $n$.

\end{proof}

The following is the key lemma.\\

\begin{lemma}

Let $(M,\tau_M)$ and $(N,\tau)$ be two tracial von Neumann algebras. Let $\sigma\in N_*$, there is a unique normal linear map $\Phi_\sigma^\omega:(M\ot N)^\omega\to M^\omega$ satisfying:\\
1. $\forall z=(z_n)\in(M\ot N), \Phi_\sigma^\omega(z)=(\Phi_\sigma(z_n))\in M^\omega$;\\
2. (compressibility) $||\Phi_\sigma^\omega||\leq||\sigma||$;\\
3. (module property) $\forall x\in (M\ot N)^\omega, y\in M^\omega, \Phi_\sigma^\omega((y\ot 1_{N^\omega})x)=y\Phi_\sigma^\omega(x), \Phi_\sigma^\omega(x(y\ot 1_{N^\omega}))=\Phi_\sigma^\omega(x)y$;\\
4. (central sequence preservation) $\forall x\in(M\ot N)_\omega, \Phi_\sigma^\omega(x)\in M_\omega$.

\end{lemma}

\begin{proof}
1. $\Phi_\sigma^\omega$ is well-defined, i.e. if $0=z=(z_n)\in(M\ot N)^\omega$, then $$\Phi_\sigma^\omega(z)=(\Phi_\sigma(z_n))=0\in M^\omega.$$
Note that $0=z^*z=(z_n^*z_n)\in(M\ot N)^\omega$. This implies that 
$$\lim_{n\to \omega}||z_n^*z_n||_2=0.$$
Due to the Kaplansky density theorem (Lemma 2.2),
$$\lim_{n\to\omega}z_n^*z_n=0$$ 
in the strong operator topology, and 
$$\lim_{n\to \omega}z_n^*z_n=0$$ 
in the weak operator topology. Since $\Phi_\sigma$ is normal, $$\lim_{n\to\omega}\Phi_\sigma(z_n^*z_n)=0$$ 
in the weak operator topology. We may assume $\sigma\in N_*$ is a positive state. Since $\Phi_\sigma$ is a completely positive map, $$\Phi_\sigma(z_n^*)\Phi_\sigma(z_n)\leq\Phi_\sigma(z_n^*z_n).$$ 
So 
$$\lim_{n\to\omega}\Phi_\sigma(z_n^*)\Phi_\sigma(z_n)=0$$ 
in the weak operator topology. In particular, $$\lim_{n\to\omega}||\Phi_\sigma(z_n)||_2^2=\lim_{n\to\omega}\tau_M(\Phi_\sigma(z_n^*)\Phi_\sigma(z_n))=0.$$

Next, we show that $\Phi_\sigma^\omega$ is normal.\\
Since $\sigma\in N_*$ is a normal state. $\exists h\in L^1(N)_+$, such that $$\sigma(x)=\tau_N(xh),\forall x\in N.$$ 
$\forall z\in M\ot N$,
\begin{align*}
\Phi_\sigma(z)&=\tau_M\otimes\tau_N(z(1\otimes h))\\
              &=<z(1\otimes h^\frac{1}{2}),(1\otimes h^\frac{1}{2})>_{\tau_M\otimes \tau_N}
\end{align*}
$\forall z=(z_n)\in (M\ot N)^\omega$,
\begin{align*}
\Phi_\sigma^\omega(z)=(\Phi_\sigma(z_n))&=<z_n(1\otimes h^\frac{1}{2}),(1\otimes h^\frac{1}{2})>_{\tau_M\otimes\tau_N}\\
&=<zk,k>_{(\tau_M\otimes\tau_N)^\omega},
\end{align*}
where $k=(1\otimes h^\frac{1}{2})\in_\omega L^2((M\ot N)^\omega,(\tau_M\otimes\tau_N)^\omega)$.\\

2. Step 1: the operator norm of a slice mapping on $l^\infty$.\\
First, we define a slice mapping on the bounded sequence algebra:
$$\Phi_\sigma: l^\infty(M\ot N)\to l^\infty(M),$$
$$\Phi_\sigma((z_n)_{n\in\omega})=((id_M\otimes\sigma)(z_n))_{n\in N},$$
where $id_M\otimes\sigma:M\ot N\to M$ is the standard slice mapping on von Neumann tensor product, and it satisfies $(id_M\otimes\sigma)(a\otimes b)=\sigma(b)a$.\\
It is obvious that $||id_M\otimes\sigma||=||\sigma||$.\\
So for any bounded sequence $(z_n)\in l^\infty(M\ot N)$, we have
\begin{align*}
||\Phi_\sigma(z_n)||_{l^\infty(M)}&=\sup_{n\in N}||(id_M\otimes\sigma)(z_n)||\\
                                  &\leq ||\sigma||\sup_{n\in N}||z_n||\\
                                  &=||\sigma||||(z_n)||_{l^\infty(M\ot N)}.
\end{align*}
That is $\Phi_\sigma\leq ||\sigma||$.\\
Step 2: the mapping keep trace zero ideal(good definition).\\
To induce the quotient map on the ultrapower, it needs to prove $\Phi_\sigma$ maps a trace zero ideal $I_\omega(M\ot N)$ to $I_\omega(M)$, that is:\\
if $\lim_{n\to\omega}||z_n||_2=0$, then
$$\lim_{n\to\omega}||(id_M\otimes\sigma)(z_n)||_2=0.$$
Without loss of generality, we set $\sigma\geq 0$ and $\sigma(1)=1$. Due to the Kaplansky density theorem (Lemma 2.2),
$$||z_n||_2\to 0\iff z_n\to 0$$
in the $*$-strong operator topology, then
$$z_n^*z_n\to 0$$
in the strong operator topology. It implies
$$z_n^*z_n\to 0$$
in the weak operator topology.
\begin{align*}
||\Phi_\sigma(z_n)||_2^2&=\tau(\Phi_\sigma((z_n)^*\Phi(z_n)))\\
                        &\leq\tau(\Phi_\sigma(z_n^*z_n))\\
                        &=\tau\otimes\sigma(z_n^*z_n)\to 0.
\end{align*}
This is because $\sigma$ is normal, $\tau\ot\sigma$ is ultraweakly continuous, and it is continuous in the weak topology.\\
Let $\sigma=\sigma_1-\sigma_2+i(\sigma_3-\sigma_4)$, where $\sigma_i(i=1,...,4)$ is a normal state, and
$$||\Phi_\sigma(z_n)||_2\leq||\sum_{i=1}^4\Phi_{\sigma_i}(z_n)||_2.$$
Since $||z_n||_2\to 0$, $||\Phi_{\sigma_i}(z_n)||_2\to 0(n\to\omega)$, and it implies $||\Phi_\sigma(z_n)||_2\to 0$.\\
That is $\Phi_\sigma^\omega(z)\in I_\omega(M)$. The map $\Phi_\sigma^\omega$ keeps ideal, and it can induce a well-defined quotient map: 
$$\Phi_\sigma^\omega:(M\ot N)^\omega\to M^\omega.$$
Step 3: let $x=(x_n)\in(M\ot N)^\omega$. From step1, $||\Phi_\sigma||\leq||\sigma||$. And
\begin{align*}
||\Phi_\sigma^\omega(x)||&=||(\Phi_\sigma(x_n))||\\
                         &\leq \sup_n||\Phi_\sigma(x_n)||\\
                         &\leq \sup_n||\Phi_\sigma||||x_n||\\
                         &\leq ||\sigma||\sup_n||x_n||\\
                         &\leq ||\sigma||||x||.
\end{align*}
So $||\Phi_\sigma^\omega||\leq||\sigma||$.\\

3. It is obvious.\\

4. Let $x\in(M\ot N)_\omega$, then for $\forall a\in M$, we have $[x,a\otimes 1_N]=0$. Applying $\Phi_\sigma$:
$$0=\Phi_\sigma^\omega([x,a\otimes 1_N])=[\Phi_\sigma^\omega(x),a],$$
so $\Phi_\sigma^\omega(x)$ commutes with $a\in M$, that is, $\Phi_\sigma^\omega(x)\in M_\omega$.\\
\end{proof}

\begin{theorem}
Let $M,N$ be super McDuff $\II$ factors. Then $M\ot N$ is also super McDuff.
\end{theorem}

\begin{proof}
Since the tensor product of $\II$ factors is also a $\II$ factor, $M \ot N$ is a $\II$ factor. We need to prove its central sequence algebra $(M\ot N)_w$ is central trival, that is $Z((M\ot N)_\omega)=C$.\\

Step 1: the slice of central elements belongs to the center of $M_\omega$.\\
Let $z\in Z((M\ot N)_\omega)$, that is, $z$ is the center element of $(M\ot N)_\omega$. For any $\sigma\in N_*$, by the property 4 of Lemma 4.5, $\Phi_\sigma^\omega(z)\in M_\omega$.\\
Further, we prove $\Phi_\sigma^\omega(z)\in Z(M_\omega)$.
For any $x\in M_\omega$, we define $\iota_M(x)=(x_n\otimes 1_N)\in (M\ot N)^\omega$, where $x=(x_n)$.\\
We need to verify: $\iota_M(x)\in(M\ot N)_\omega$.
For any $a \otimes b\in M\ot N$, we have
$$[x_n\otimes 1_N, a\otimes b]=[x_n,a]\otimes b.$$
Since $x\in M_\omega$, $\lim_{n\to \omega}||[x_n,a]||_2=0$, thus
$$\lim_{n\rightarrow \omega}||x_n\otimes 1_N,a\otimes b]||_2=\lim_{n\to \omega}||[x_n,a]||_2||b||_2=0.$$
That is $[\iota_M(x),a\otimes b]=0$, thus $\iota_M(x)\in(M\ot N)_\omega$.
Since $z\in Z((M\ot N)_\omega)$, $z\iota_M(x)=\iota_M(x)z$. Applying $\iota_M$, by property 3 of Lemma 4.5, 
$$\Phi_\sigma(z\iota_M(x))=\Phi_\sigma(z)x, \Phi_\sigma(\iota_M(x)z)=x\Phi_\sigma(z),$$
so $[\Phi_\sigma(z),x]=0$. For the arbitrary of $x$, $\Phi_\sigma(z)\in Z(M_\omega)$.\\

Step 2: the image of slice mapping is scalar.\\
For $M$ is a super McDuff factor, $Z(M_\omega)=C$, there exist $\lambda_\sigma\in C$, such that $\Phi_\sigma(z)=\lambda_\sigma 1_{M^\omega}$.\\

Step 3: construct $b\in N$.\\
We define a linear functional $f:N_*\rightarrow C, f(\sigma)=\lambda_\sigma$. From the compressibility of $\Phi$,
$$|f(\sigma)|=|\lambda_\sigma|=||\Phi_\sigma(z)||\leq||\sigma||||z||,$$
so $f$ is a bounded linear functional on $N_*$.
By the duality of von Neumann algebras, $N$ is in the dual of its predual $N_*$, so there exist a unique $b\in N$, such that
$$f(\sigma)=\sigma(b), \forall \sigma\in N_*.$$
So, for $\forall \sigma\in N_*$, we have
$$\Phi_\sigma(z)=\sigma(b)1_{M^\omega}=\Phi_\sigma(1_M\otimes b).$$\\

Step 4: we prove $z$ is a constant sequence $1_M\otimes b$.\\
It needs to verify for any $\sigma\in N_*$, $\Phi_\sigma^\omega(z)=\Phi_\sigma^\omega(1_M\otimes b) \implies z=1_M\otimes b$.\\
That is to prove for any $y\in Z((M\ot N)_\omega), \Phi_\sigma^\omega(y)=0\implies y=0$.\\
Let $\sigma=\tau_N$, 
$$0=\Phi_{\tau_N}^\omega(y)=(\Phi_{\tau_N}(y_n))\in M^\omega$$
\begin{align*}
    \iff 0&=\lim_{n\to\omega}||\tau_M(\Phi_{\tau_N}(y_n))||_2^2\\
          &=\lim_{n\to\omega}\tau_M\ot\tau_N(y_n^*y_n)\\
          &=\lim_{n\to\omega}||y_n||_{2,M\ot N}
\end{align*}
$$\iff 0=y=(y_n)\in(M\ot N)^\omega.$$\\

Step 5: it is to prove $z$ is a scalar.\\
Since $z\in (M\ot N)_\omega=(M\ot N)'\cap(M\ot N)^\omega$, $z$ commutes with all elements in $M\ot N$, that is, $z\in Z(M\ot N)$.\\ 
Since $M, N$ are factors and $M\ot N$ is a factor, $Z(M\ot N)=C$. So there exists $\lambda_\sigma\in C$, such that 
$$z=\lambda_\sigma 1_{M\ot N}=\lambda_\sigma 1_{(M\ot N)^\omega}.$$ 
So $Z((M\ot N)_\omega)=C$.

The center of $(M\ot N)_\omega$ is trival, that is $Z((M\ot N)_\omega)=C$, so $(M\ot N)_\omega$ is a $\II$ factor, so $M\ot N$ is a super McDuff factor. 
\end{proof}

\begin{remark}
This result shows that the class of super McDuff $\II$ factors is closed under finite tensor products, extending the classical stability of McDuff factors under tensor products.
\end{remark}

\end{document}